\documentclass[11pt,a4paper]{amsart}
\usepackage[T1]{fontenc}
\usepackage[utf8]{inputenc}
\usepackage{lmodern}
\usepackage{amsmath,amssymb,amsthm}

\usepackage[a4paper,margin=23mm,headheight=14pt]{geometry}
\usepackage{enumitem}
\usepackage[hidelinks,unicode]{hyperref}
\hypersetup{pdftitle={Condensations of Cp(X) and Cp*(X) onto Banach Spaces and Borel Regularity of Their Inverses},pdfauthor={Jerzy Kakol and Wieslaw Sliwa}}
\setlist[enumerate]{label=\textup{(\roman*)},leftmargin=*,itemsep=3pt,topsep=5pt}
\newtheorem{theorem}{Theorem}[section]
\newtheorem{lemma}[theorem]{Lemma}
\newtheorem{proposition}[theorem]{Proposition}
\newtheorem{corollary}[theorem]{Corollary}
\theoremstyle{definition}

\newtheorem{example}[theorem]{Example}

\theoremstyle{remark}
\newtheorem{remark}[theorem]{Remark}
\numberwithin{equation}{section}
\newcommand{\R}{\mathbb R}
\newcommand{\N}{\mathbb N}

\newcommand{\Q}{\mathbb Q}
\newcommand{\Cp}{C_p}
\newcommand{\CDs}{C_D^*}
\newcommand{\CD}{C_D}
\newcommand{\Sig}{\boldsymbol{\Sigma}}
\newcommand{\PiC}{\boldsymbol{\Pi}}
\newcommand{\Kc}{\mathcal K}
\newcommand{\restr}{\mathbin{\upharpoonright}}
\newcommand{\id}{\operatorname{id}}
\newcommand{\supp}{\operatorname{supp}}
\newcommand{\WF}{\mathrm{WF}}
\newcommand{\Tr}{\mathrm{Tr}}

\title[Condensations of $C_p(X)$ and $C_p^*(X)$]{Condensations of $C_p(X)$ and $C_p^*(X)$ onto Banach Spaces and Borel Regularity of Their Inverses}
\author{Jerzy K\k{a}kol}
\address{Faculty of Mathematics and Computer Science, Adam Mickiewicz University, Pozna\'n, Poland}
\email{kakol@amu.edu.pl}
\author{Wies\l aw \'Sliwa}
\address{University of Rzesz\'ow, Rzesz\'ow, Poland}
\email{wsliwa@ur.edu.pl; sliwa@amu.edu.pl}
\date{December 4, 2026}
\subjclass[2020]{Primary 54C35, 03E15; Secondary 46E10, 54H05}
\keywords{Condensation, pointwise function space, bounded continuous functions, Hilbert space, analytic set, Borel inverse, weak Banach space}
\begin{document}
\begin{abstract}

We study continuous bijections (condensations) from the pointwise function spaces $C_p(X)$ and $C_p^*(X)$ of continuous and bounded continuous real-valued functions, respectively, onto Banach and locally convex spaces, with particular emphasis on the Borel regularity of their inverses. We prove in ZFC that $C_p(X)$ condenses onto $\ell_2$, and hence onto every infinite-dimensional separable Banach space, whenever $X$ is an infinite analytic metrizable space (or a $\PiC^1_1$-complete subspace of a Polish space). For analytic metrizable $X$, we also show that the space $C_p^*(X)$ of bounded continuous functions condenses onto $\ell_2$ if and only if $X$ is nondiscrete. The same condensation conclusion for $C_p^*(X)$ holds when $X$ is $\PiC^1_1$-complete. The analytic case extends a recent result of Krupski and Marciszewski \cite[Proposition~1.3]{KM}.

For separable metrizable spaces $X$, we then characterize the local Borel regularity of inverse condensations: for either $C_p(X)$ or $C_p^*(X)$ and a Polish range, $X$ is $\sigma$-compact precisely when the inverse is Borel measurable on some nonempty open subset of the range. For $C_p^*(X)$, only finitely many inverse evaluation coordinates can be continuous on a fixed nonempty open subset. On the Baire space, we characterize for both function spaces the sets of evaluation coordinates of an inverse condensation that are Borel on every nonempty open subset of the range.

Finally, we characterize the infinite separable Rosenthal compacta $K$ for which $C_p(K)=C_p^*(K)$ condenses onto $\ell_2$.

\end{abstract}
\maketitle

\section{Introduction and main results}

A \emph{condensation} is a continuous bijection, with no continuity assumption on its inverse. All function spaces in this paper consist of real-valued continuous functions. For a Tychonoff space $X$, the notation $\Cp(X)$ denotes $C(X,\R)$ equipped with the topology of pointwise convergence. We write $C_p^*(X)$ for the subspace of bounded functions, also endowed with the pointwise topology. Unless a weak topology is explicitly indicated, a Banach space, and in particular $\ell_2$, carries its norm topology.

Recent work has clarified the distinction between condensations and homeomorphisms in comparisons of pointwise function spaces with weak Banach spaces. Kania and K\k{a}kol \cite{KK} proved that, for compact Hausdorff $K$ and infinite-dimensional Banach $E$, a condensation $\Cp(K)\to(E,w)$ cannot have an inverse continuous at the image of the zero function. Krupski and Marciszewski \cite{KM} obtained a corresponding everywhere-discontinuity theorem for arbitrary infinite Tychonoff spaces. Their Proposition~1.3 provides condensations of both $C_p(X)$ and $C_p^*(X)$ onto every infinite-dimensional separable Banach space with the weak topology whenever $X$ is a nondiscrete $\sigma$-compact metrizable space. In fact, their proof constructs a condensation onto the normed  space: one simply omits the final identity map from the norm topology to the weak topology.

The norm-topology conclusion in the $\sigma$-compact case is therefore not a new result of the present paper. Our first purpose is to pass beyond $\sigma$-compact spaces. The relevant compact-condensation theorem was proved by Michalewski \cite{Mi}; an additional topological step is a stabilization argument, adapted to the bounded-function case when necessary. Our second purpose is to identify precisely the obstruction to local
Borel regularity of the inverse for both $C_p(X)$ and $C_p^*(X)$.
This obstruction admits a formulation that does not require any
definability assumption on $X$.
We then prove its sharpness on the Baire space for both function spaces,
by prescribing exactly the scalar coordinates of the inverse that are
Borel, with the same set on every nonempty open subset of the range.

Our main results are as follows.
\begin{theorem}\label{thm:analytic}
Let $X$ be an infinite analytic metrizable space. Then $\Cp(X)$ admits a condensation onto $\ell_2$. Moreover, $C_p^*(X)$ condenses onto $\ell_2$ if and only if $X$ is nondiscrete.
\end{theorem}
Consequently, by the Anderson--Kadec theorem \cite{A66,Kad67}, $C_p(X)$ condenses onto every infinite-dimensional separable Banach space, and so does $C_p^*(X)$ if $X$ is nondiscrete.
\begin{theorem}\label{thm:coanalytic}
Let $P$ be a Polish space and let $X\subseteq P$ be $\PiC^1_1$-complete with respect to continuous reductions. Then both $\Cp(X)$ and $C_p^*(X)$ admit condensations onto $\ell_2$.
\end{theorem}

The second theorem is a ZFC assertion. For $C_p(X)$, its proof follows from the trace-space results of Andretta and Marcone \cite[Lemmas~2.3, 4.1 and 4.2(2)]{AM}, Michalewski's condensation theorem \cite[Theorem~3]{Mi}, and the stabilization argument. For $C_p^*(X)$, the proof uses a separate parametric oscillation construction to establish $\PiC^1_2$-completeness of bounded trace spaces under continuous reductions in ZFC. Oscillation methods for bounded function spaces already occur in Dole\v{z}al and Vejnar \cite[Theorem~11 and Proposition~14]{DV}; we do not present oscillation itself as a new technique. Completeness of $X$ is essential for the argument below; we make no such claim for arbitrary coanalytic $X$.

\begin{theorem}\label{thm:inverse}
Let $X$ be a separable metrizable space, let $Y$ be Polish,
and let $Z_X$ be either $\Cp(X)$ or $C_p^*(X)$.
Suppose that $\Phi:Z_X\to Y$ is a condensation.
The following conditions are equivalent:
\begin{enumerate}
\item $X$ is $\sigma$-compact;
\item $\Phi^{-1}:Y\to Z_X$ is Borel measurable;
\item there is a nonempty open set $U\subseteq Y$ such that
$\Phi^{-1}\restr U:U\to Z_X$ is Borel measurable.
\end{enumerate}
\end{theorem}
Consequently, for a non-$\sigma$-compact separable metrizable space $X$, the inverse of every condensation onto a Polish space fails to be Borel on every nonempty open subset of the range. This local assertion is different from discontinuity at every individual point. It also concerns a different target topology from the weak-topology results of \cite{KK,KM}. Moreover, for bounded functions, Proposition~\ref{prop:finite-continuity} gives a sharper distinction: at most finitely many inverse evaluation coordinates can be continuous on a fixed nonempty open subset of a Polish range.

To state the realization result, for a condensation
$\Phi:Z_X\to Y$ from either $Z_X=\Cp(X)$ or $Z_X=C_p^*(X)$
and a nonempty open $U\subseteq Y$, put
\[
 M_\Phi(U)=\{x\in X:U\ni y\longmapsto(\Phi^{-1}y)(x)
 \text{ is Borel measurable}\}.
\]
Proposition~\ref{prop:scalar} shows that $M_\Phi(U)$ is closed and $\sigma$-compact whenever $X$ is separable metrizable and $Y$ is Polish. The following theorem gives an exact realization on the Baire space.

\begin{theorem}\label{thm:realization}
For a subset $A\subseteq\N^{\N}$, the following are equivalent:
\begin{enumerate}
\item $A$ is closed and $\sigma$-compact;
\item for each $Z$ in the two-element family
$\{\Cp(\N^{\N}),\,C_p^*(\N^{\N})\}$ there exists a
condensation $\Phi:Z\to\ell_2$ such that
\[
 M_\Phi(U)=A\qquad\text{for every nonempty open }U\subseteq\ell_2.
\]
\end{enumerate}
\end{theorem}
Thus in either function space the coordinates indexed by $A$ may be
made globally Borel, while every other coordinate fails to be Borel
on every nonempty open subset of the target. The empty set is allowed. The proof in Section~\ref{sec:realization} separates a $\sigma$-compact exceptional set by a relative homeomorphism of the Baire space, and then combines two condensations through a linear change of variables. The resulting realization argument is distinct from the classical existence ingredients.

The proofs use Dobrowolski--Marciszewski's classification of trace spaces \cite{DM}, Pytkeev's theorem \cite{Py}, Michalewski's compact-condensation theorem \cite{Mi}, and descriptive-set-theoretic results of Andretta--Marcone and Kechris \cite{AM,K97}. The proofs do not use a theorem of \cite{KK} or \cite{KM} as an input. Nevertheless, both papers are relevant to the context, and the overlap with \cite[Proposition~1.3]{KM} is explicitly acknowledged above.

We collect some   explicit examples of  non-$\sigma$-compact domains, including the Baire space $\N^{\N}$, the irrationals, infinite-dimensional separable Banach and Fr\'echet spaces, $\R^{\N}$, and the analytic non-Polish spaces $\Q^{\N}$ and $\Q\times\N^{\N}$. The space of well-founded trees provides a nonanalytic example.

Section~\ref{sec:rosenthal} gives a complementary criterion for infinite separable Rosenthal compacta: a condensation onto $\ell_2$ exists exactly when the cylindrical measurable structure of $C(K)$ is standard Borel. The criterion yields inheritance by complemented spaces $C(L)$ and a contrasting example of failure under continuous images of compacta. Its descriptive background is explicitly attributed to Godefroy and Marciszewski--Pol.

The next section collects the descriptive-set-theoretic terminology used
throughout, with particular attention to the coanalytic completeness and
hyperspace arguments.

\section{Preliminaries}\label{sec:preliminaries}

We recall the descriptive-set-theoretic terminology used below, especially in
Section~\ref{sec:coanalytic}. Standard references are \cite{K95,K97}.
Throughout, $\N=\{1,2,\ldots\}$, $Q=[0,1]^{\N}$ is the Hilbert cube,
$2^{\N}$ is the Cantor space, and $\N^{\N}$ is the Baire space; all
products carry the product topology. A space is \emph{$\sigma$-compact}
if it is a countable union of compact subspaces. A \emph{Polish space}
is a separable completely metrizable space, while a \emph{zero-dimensional}
space has a base of clopen sets. An $F_\sigma$ set is a countable union
of closed sets and a $G_\delta$ set is a countable intersection of open
sets. In particular, a $G_\delta$ subspace of a Polish space is Polish.
A \emph{$\pi$-base} of a topological space $Y$ is a family of
nonempty open sets such that every nonempty open subset of $Y$
contains a member of this family. In particular, every second-countable
space has a countable $\pi$-base.

\medskip\noindent\textbf{Projective classes.}
For a Polish space $P$, a subset $A\subseteq P$ is \emph{analytic}, or
$\Sig^1_1$, if it is the continuous image of a Polish space; it is
\emph{coanalytic}, or $\PiC^1_1$, if $P\setminus A$ is analytic.
More generally, a metrizable space is called analytic if it is a
continuous image of a Polish space, without requiring it to be Polish
itself. The next projective level is given by projections of
coanalytic sets: $A\subseteq P$ belongs to $\Sig^1_2$ if there is a
coanalytic set $B\subseteq P\times\N^{\N}$ with
$A=\{x\in P:\exists y\in\N^{\N},\ (x,y)\in B\}$;
$\PiC^1_2$ consists of the complements of such sets. These are
\emph{boldface} pointclasses; all descriptive complexity statements
are relative to the specified ambient Polish space.

\medskip\noindent\textbf{Reductions and completeness.}
Let $\Gamma$ denote one of these pointclasses and let $A\subseteq P$,
where $P$ is Polish. We say that $A$ is $\Gamma$-\emph{hard} (under
continuous reductions) if for every zero-dimensional Polish space
$Z$ and every $B\in\Gamma(Z)$ there is a continuous map
$u:Z\to P$ such that $B=u^{-1}(A)$. If also $A\in\Gamma(P)$,
then $A$ is $\Gamma$-\emph{complete}. A \emph{Borel reduction} has
the same defining identity with $u$ merely Borel measurable.
Continuous hardness always implies Borel hardness, but the converse
is not a matter of definition. In the $\PiC^1_1$ case, the needed
converse for completeness is the theorem of Kechris \cite{K97}.
In particular, the phrase ``coanalytic-complete'' in this paper
means $\PiC^1_1$-complete under continuous reductions.

\medskip\noindent\textbf{Borel structures.}
For a topological space $P$, let $\mathcal B(P)$ be its Borel
$\sigma$-algebra. A \emph{standard Borel space} is a measurable space
Borel isomorphic to a Borel subset of a Polish space; a Borel
isomorphism is a bijection measurable in both directions.
We use Borel measurability with respect to the full Borel
$\sigma$-algebras of the indicated spaces. In particular, measurability into either $\Cp(X)$ or $C_p^*(X)$ means measurability with respect to the full Borel $\sigma$-algebra of that function space, not merely measurability of individual evaluations.
Every Polish space has a standard Borel structure and a countable base.
We use the Lusin--Souslin theorem (the image of a Borel injection
between standard Borel spaces is Borel, and the inverse on its image
is Borel) and the analytic separation theorem (two disjoint analytic
subsets of a Polish space are separated by a Borel set); see
\cite[Sections~14--15]{K95}.

\medskip\noindent\textbf{Trace spaces.}
For a separable metrizable space $X$ and a countable dense subset
$D\subseteq X$, we use the notation
\[
\begin{aligned}
\CD(X)&=\{f\restr D:f\in C(X,\R)\},\\
\CDs(X)&=\{f\restr D:f\in C^*(X)\},\\
C_D^{[-1,1]}(X)&=\{f\restr D:f\in C(X,[-1,1])\}.
\end{aligned}
\]
These are subspaces of $\R^D$ with the induced product topology.
Density of $D$ gives
\[
\CDs(X)=\CD(X)\cap\bigcup_{m\ge1}[-m,m]^D,
\qquad C_D^{[-1,1]}(X)=\CD(X)\cap[-1,1]^D.
\]
The symbol $r_D$ denotes restriction to $D$, on either function space.

\medskip\noindent\textbf{Hyperspaces.}
For Polish $W$, write $\Kc(W)$ for the space of nonempty compact
subsets of $W$ with the \emph{Vietoris topology}, generated by the
sets $\{K:K\cap U\ne\varnothing\}$ and $\{K:K\subseteq U\}$,
where $U$ ranges over open subsets of $W$. This hyperspace is
Polish. If $A\subseteq W$, put
$\Kc(A)=\{K\in\Kc(W):K\subseteq A\}$,
with the subspace topology; no Polishness of $\Kc(A)$ is presumed.
For a Banach space $E$, $E_w$ denotes
the ordinary weak topology $\sigma(E,E^*)$; on a dual space the
notation $w^*$ specifies the weak-star topology $\sigma(E^*,E)$.
For a real Banach space \(E\), the cylindrical \(\sigma\)-algebra \(\operatorname{Cyl}(E)\) is the smallest \(\sigma\)-algebra on \(E\) that makes every continuous linear functional \(x^*\in E^*\) measurable.

 Equivalently,  \[ \operatorname{Cyl}(E) = \sigma\bigl\{ (x^*)^{-1}(B): x^*\in E^*,\ B\in\mathcal B(\mathbb R) \bigr\}. \]

\section{Trace spaces and their Borel structures}

For a countable dense subset $D$ of a separable metrizable space
$X$, we use $\CD(X)$, $\CDs(X)$ and $r_D$ as defined in
Section~\ref{sec:preliminaries}. In particular, the trace spaces
carry the subspace topology inherited from $\R^D$, not the
pointwise topology on all of $X$.

The following standard observation, which is \cite[Lemma~2.2]{AM}, makes the countable coding precise.

\begin{lemma}\label{lem:traceborel}
If $X$ is separable metrizable and $D\subseteq X$ is countable dense, then $r_D:\Cp(X)\to\CD(X)$ is a condensation and a Borel isomorphism.
\end{lemma}
\begin{proof}
The map $r_D$ is continuous and onto by definition, and it is injective because continuous functions agreeing on a dense set agree everywhere.

For completeness, consider the Borel measurability of its inverse. The space $\Cp(X)$ has a countable network. Indeed, fix a countable base $\mathcal U$ for $X$ and the family of open intervals with rational endpoints. All finite intersections of sets of the form
\[
\{f\in C(X):f(V)\subseteq I\},\qquad V\in\mathcal U,
\]
where $I$ is such an interval, form a countable network. To verify this, start with a basic pointwise neighborhood of $f$, and use continuity of $f$ to choose, around each of its finitely many prescribed points, a base neighborhood on which the corresponding rational interval condition holds. A space with a countable network is hereditarily Lindel\"of. It follows that every open subset of $\Cp(X)$ is a countable union of basic pointwise open sets.

For $x\in X$, choose a sequence $(d_n)$ in $D$ converging to $x$. For every $a\in\CD(X)$,
\[
(r_D^{-1}a)(x)=\lim_{n\to\infty}a(d_n).
\]
The right-hand side is a pointwise limit of continuous real-valued functions on $\CD(X)$, and hence is Borel. Inverse images under $r_D^{-1}$ of basic pointwise open sets are therefore Borel. The countable-union observation proves the assertion for every open set.
\end{proof}

The restriction of $r_D$ to $C_p^*(X)$ is likewise a condensation
and a Borel isomorphism onto $\CDs(X)$. Indeed, it is the restriction
of the Borel isomorphism in Lemma~\ref{lem:traceborel} to the
corresponding subspaces, with their full subspace Borel structures.

Set
\[
\sigma=\{a\in\R^{\N}:a_n=0\text{ for all but finitely many }n\},
\qquad S=\sigma^{\N},
\]
with the indicated product subspace topologies. We shall use the following precise part of the theorem of Dobrowolski and Marciszewski \cite[Theorem~6.2]{DM}: if $X$ is separable metrizable and nondiscrete, and $D$ is countable dense in $X$, then
\begin{equation}\label{eq:DM}
\begin{split}
X\text{ is }\sigma\text{-compact}
&\quad\Longleftrightarrow\quad \CD(X)\text{ is analytic}\\
&\quad\Longleftrightarrow\quad \CD(X)\text{ is Borel in }\R^D\\
&\quad\Longleftrightarrow\quad \CD(X)\cong S.
\end{split}
\end{equation}
Here $\cong$ means homeomorphism; linearity is not asserted.
The quoted theorem gives the stronger absolute $F_{\sigma\delta}$
classification and, crucially, the bounded version
\cite[Theorem~6.2(e)--(g)]{DM}:
\begin{equation}\label{eq:DM-bounded}
\begin{split}
X\text{ is }\sigma\text{-compact}
&\quad\Longleftrightarrow\quad \CDs(X)\text{ is analytic}\\
&\quad\Longleftrightarrow\quad \CDs(X)\text{ is Borel in }\R^D\\
&\quad\Longleftrightarrow\quad \CDs(X)\cong S.
\end{split}
\end{equation}
If $X$ is discrete and separable, it is countable,
$\Cp(X)=\R^X$ is Polish, and
$C_p^*(X)=\bigcup_{m\ge1}[-m,m]^X$ is Borel in $\R^X$.
Combining these observations with Lemma~\ref{lem:traceborel}
and its bounded version, we obtain
\begin{equation}\label{eq:standard}
X\text{ is }\sigma\text{-compact}
\quad\Longleftrightarrow\quad
\Cp(X)\text{ has a standard Borel structure},
\end{equation}
and likewise
\begin{equation}\label{eq:standard-bounded}
X\text{ is }\sigma\text{-compact}
\quad\Longleftrightarrow\quad
C_p^*(X)\text{ has a standard Borel structure}.
\end{equation}
For the reverse implications, a Borel injection from a standard
Borel space into $\R^D$ has Borel image by Lusin--Souslin
\cite[Theorem~15.1 and Corollary~15.2]{K95},
and then \eqref{eq:DM} or \eqref{eq:DM-bounded} applies.

For related characterizations of the $\sigma$-compactness of a metrizable space $X$ in terms of the Lusin and Suslin properties of $C_p(X)$, see \cite[Corollary~1.8]{BW}.

\section{Stabilization and the classical sigma-compact case}

If a Tychonoff space $X$ is not pseudocompact, then $C_p(X)$ contains a complemented copy of $\R^{\N}$ (see \cite[Proposition~4.2 and the proof of Theorem~4.18]{Arh}). Since $\R^{\N}$ is linearly homeomorphic to its square, we obtain the following lemma.
\begin{lemma}\label{lem:split}
If $X$ is a non-pseudocompact Tychonoff space, then $\Cp(X)$ is linearly homeomorphic to $\Cp(X)\times\R^{\N}$.
\end{lemma}
This lemma leads to the following useful consequence.
\begin{proposition}\label{prop:stabilize}
Let $Z$ be a topological space such that $Z\cong Z\times\R^{\N}$. If $Z$ admits a condensation onto $Q$, then it condenses onto $\ell_2$. In particular, if $X$ is a non-pseudocompact Tychonoff space and $\Cp(X)$ condenses onto $Q$, then it condenses onto $\ell_2$.
\end{proposition}
\begin{proof}
Let $J:Z\to Z\times\R^{\N}$ be a homeomorphism and let $q:Z\to Q$ be a condensation. Then
\[
(q\times\id_{\R^{\N}})\circ J:
Z\longrightarrow Q\times\R^{\N}
\]
is a condensation. The range is a separable, closed, convex, non-locally compact subset of the Fr\'echet space $\R^{\N}\times\R^{\N}$. It is therefore homeomorphic to $\ell_2$ by the Klee--Dobrowolski--Toru\'nczyk classification, as stated in \cite[Theorem~1]{BC}.  The final assertion follows from Lemma~\ref{lem:split}.
\end{proof}

We record the classical $\sigma$-compact argument in order to make the dependence on older sources explicit. This is the same underlying construction that appears in \cite[proof of Proposition~1.3]{KM}; it is not asserted as a new result.

\begin{proposition}\label{prop:sigma}
For every infinite $\sigma$-compact metrizable space $X$, the space $\Cp(X)$ admits a condensation onto $\ell_2$.
\end{proposition}
\begin{proof}
If $X$ is discrete, then it is countably infinite and $\Cp(X)=\R^{\N}\cong\ell_2$, again by \cite[Theorem~1]{BC}.

Suppose that $X$ is nondiscrete. Fix a countable dense $D\subseteq X$. By \eqref{eq:DM}, $r_D$ followed by a homeomorphism gives a condensation $\Cp(X)\to S$.

The space $S$ is a Borel subspace of $(\R^{\N})^{\N}$. It is not $\sigma$-compact: the set
\[
L=\{(n,0,0,\ldots):n\in\N\}
\]
is closed discrete in $\sigma$, so $L^{\N}$ is a closed subspace of $S$ homeomorphic to the Baire space $\N^{\N}$. Since $\N^{\N}$ is not $\sigma$-compact \cite[Exercise~4.11]{K95}, neither is $S$.

Pytkeev's theorem \cite[Theorem~1]{Py} now gives a condensation $S\to Q$. Splitting off the first coordinate of a finitely supported sequence yields $\sigma\cong\R\times\sigma$. Thus
\[
S\cong (\R\times\sigma)^{\N}\cong S\times\R^{\N}.
\]
Apply Proposition~\ref{prop:stabilize} and compose with the condensation $\Cp(X)\to S$.
\end{proof}

We are ready to prove  Theorem~\ref{thm:analytic}.
\begin{proof}[Proof of Theorem~\ref{thm:analytic}]
For $C_p(X)$, the $\sigma$-compact case follows from Proposition~\ref{prop:sigma}. Otherwise, by \cite[Section~4 (Corollary)]{Mi}, the space $C_p(X)$ admits a condensation onto the Hilbert cube $Q$. Since $X$ is metrizable and noncompact, it is not pseudocompact, so Proposition~\ref{prop:stabilize} completes the proof of the first assertion.

We turn to $C_p^*(X)$. Suppose first that $X$ is nondiscrete. Fix a countable dense subset $D\subseteq X$ and put
\[
 C_D^*(X)=\{f\restr D:f\in C^*(X)\}\subseteq\R^D.
\]
If $X$ is $\sigma$-compact, the bounded version of the classification in \cite[Theorem~6.2]{DM} yields $C_D^*(X)\cong\sigma^{\N}$. This space is Borel and is not $\sigma$-compact: it contains a closed copy of the Baire space $\N^{\N}$, as in the proof of Proposition~\ref{prop:sigma}. By Pytkeev's theorem \cite[Theorem~1]{Py}, it admits a condensation onto $Q$.

If $X$ is not $\sigma$-compact, then $C_D^*(X)$ is coanalytic by the bounded version of \cite[Lemma~2.3]{AM}. Moreover,
\[
 C_D^*(X)\cap[-1,1]^D=C_D(X)\cap[-1,1]^D,
\]
and the latter set is $\PiC^1_1$-complete by \cite[Theorem~3.3]{AM}. The natural inclusion $[-1,1]^D\hookrightarrow\R^D$ is a continuous reduction, so $C_D^*(X)$ is $\PiC^1_1$-complete. Michalewski's theorem \cite[Theorem~3]{Mi} therefore yields a condensation onto $Q$. In either case, composition with the restriction map gives a condensation
\[
 q:C_p^*(X)\longrightarrow Q.
\]

We claim that
\begin{equation}\label{eq:bounded-absorption}
 C_p^*(X)\cong C_p^*(X)\times\R^{\N}.
\end{equation}
Choose a nonisolated point $x_0\in X$ and a sequence of distinct points $x_n\to x_0$. The set $S=\{x_0\}\cup\{x_n:n\in\N\}$ is closed in $X$. Choose continuous functions $\varphi_n:X\to[0,1]$, $n\in\N$, such that $\varphi_n(x_n)=1$, $x_0\notin\supp\varphi_n$, and the family $(\supp\varphi_n)_{n\in\N}$ is pairwise disjoint and locally finite in $X\setminus\{x_0\}$. This is possible by metrizability. For $g\in C(S)$ define
\[
 E(g)(x)=g(x_0)+\sum_{n=1}^{\infty}
       \bigl(g(x_n)-g(x_0)\bigr)\varphi_n(x).
\]
The sum has at most one nonzero term at each point. It defines a bounded continuous function on $X$: continuity off $x_0$ follows from local finiteness, and continuity at $x_0$ follows from $g(x_n)\to g(x_0)$. Moreover, $\|E(g)\|_\infty\le\|g\|_\infty$. Every evaluation of $E(g)$ depends on at most two evaluations of $g$, so $E:C_p(S)\to C_p^*(X)$ is continuous and linear. Since $E(g)\restr S=g$, restriction $r_S$ yields a linear homeomorphism
\[
 C_p^*(X)\cong\ker r_S\times C_p(S).
\]
By \cite[Theorem~6.2]{DM}, $C_p(S)\cong\sigma^{\N}$. Since $\sigma\cong\sigma\times\R$, we have $C_p(S)\cong C_p(S)\times\R^{\N}$, proving \eqref{eq:bounded-absorption}. Proposition~\ref{prop:stabilize}, applied to the condensation $q$, now gives a condensation $C_p^*(X)\to\ell_2$.

Conversely, if $X$ is discrete, then it is countable because it is analytic and metrizable. Thus
\[
 C_p^*(X)=\bigcup_{m=1}^{\infty}[-m,m]^X
\]
is $\sigma$-compact. It cannot admit a continuous surjection onto the non-$\sigma$-compact space $\ell_2$. This proves the second assertion.
\end{proof}

The stabilization argument also identifies the exact relation between two target problems, without assuming that $X$ is analytic.

\begin{proposition}\label{prop:equivalence}
For every infinite separable metrizable space $X$, the following are equivalent:
\begin{enumerate}
\item $\Cp(X)$ admits a condensation onto $\ell_2$;
\item $\Cp(X)$ condenses onto $Q$.
\end{enumerate}
\end{proposition}
\begin{proof}
The Hilbert space $\ell_2$ is Polish and not $\sigma$-compact: its compact subsets have empty interior, and the Baire category theorem applies. Pytkeev's theorem therefore gives a condensation $\ell_2\to Q$, proving (i)$\Rightarrow$(ii).

If $X$ is noncompact, (ii)$\Rightarrow$(i) follows from Proposition~\ref{prop:stabilize}. If $X$ is compact, (i) holds by Proposition~\ref{prop:sigma}, independently of (ii).
\end{proof}

\begin{remark}\label{rem:krupski-obstruction}
Separability and metrizability alone cannot replace the hypotheses of the existence theorems. Krupski \cite[Theorem~3.1]{Kr} constructed in ZFC a subspace $X\subseteq\R$ for which $\Cp(X)$ admits no condensation onto any analytic Tychonoff space (or any $\sigma$-compact Hausdorff space). In particular, it admits no condensation onto $\ell_2$. This limitation is compatible with Proposition~\ref{prop:equivalence}.
\end{remark}

\section{Coanalytic-complete domains}\label{sec:coanalytic}

We first justify a change of ambient Polish space which is important in this argument. Merely deleting a countable set from the ambient space is not, by itself, a proof that continuous completeness is preserved.

The following elementary consequence of Kechris's theorem \cite{K97} will be useful.
\begin{lemma}\label{lem:delete}
Let $P$ be Polish, let $X\subseteq P$ be $\PiC^1_1$-complete, and let $D\subseteq X$ be countable. Put $W=P\setminus D$. Then $W$ is Polish, $X\setminus D$ is $\PiC^1_1$-complete in $W$, and $P\setminus X$ is $\Sig^1_1$-complete in $W$.
\end{lemma}
\begin{proof}
The set $W$ is a $G_\delta$ subset of $P$, hence Polish,
and $X\setminus D$ is coanalytic in $W$.
Choose $x_*\in X\setminus D$, which is possible because $X$
is non-Borel. Given a Borel reduction $s:Z\to P$ to $X$,
replace $s(z)$ by $x_*$ whenever $s(z)\in D$.
The resulting Borel map into $W$ reduces the same set to $X\setminus D$.
Thus $X\setminus D$ is Borel-$\PiC^1_1$-complete.
Kechris's theorem \cite{K97} converts this into completeness
under continuous reductions; taking complements in $W$
gives the assertion about $P\setminus X$.
\end{proof}

The next proposition extends the classical unbounded trace-space reduction of Andretta and Marcone \cite[Lemmas~4.1 and 4.2]{AM}. For bounded traces, their unbounded reciprocal-distance function cannot be used; an oscillation method appears in Dole\v{z}al--Vejnar \cite[proof of Theorem~11]{DV} under additional hypotheses. We give a parameterwise construction yielding continuous completeness in ZFC.
\begin{proposition}\label{prop:tracecomplete}
Let $P$ be Polish, let $X\subseteq P$ be $\PiC^1_1$-complete, and let $D\subseteq X$ be countable dense. Then $\CD(X)$ is $\PiC^1_2$-complete in $\R^D$. Moreover, the sets
\[
 C_D^{[-1,1]}(X)=\{f\restr D:f\in C(X,[-1,1])\}
 \quad\text{and}\quad
 C_D^*(X)=\{f\restr D:f\in C^*(X)\}
\]
are $\PiC^1_2$-complete, with respect to continuous reductions, in $[-1,1]^D$ and $\R^D$, respectively.
\end{proposition}
\begin{proof}
\emph{The unbounded case.}
Put $W=P\setminus D$ and $A=P\setminus X$. By
Lemma~\ref{lem:delete}, $A$ is $\Sig^1_1$-complete in $W$.
Consequently, $\Kc(A)$ is $\PiC^1_2$-hard in $\Kc(W)$
by \cite[Lemma~4.2(2)]{AM}. The continuous map
\[
 \Theta:\Kc(W)\to\R^D,\qquad
 \Theta(K)(a)=\frac1{d(a,K)}\quad(a\in D),
\]
where $d$ is a compatible metric on $P$, satisfies
\[
 \Theta^{-1}(\CD(X))=\Kc(A)
\]
by \cite[Lemma~4.1]{AM} (for $a\in D$, $d(a,K)>0$ because
$K$ is compact and disjoint from $D$). Hence $\CD(X)$
is $\PiC^1_2$-hard. The upper bound
$\CD(X)\in\PiC^1_2$ follows from
\cite[Lemma~2.3]{AM}, since $X\in\PiC^1_1\subseteq\Sig^1_2$.
This proves the first assertion by the classical arguments of
Andretta and Marcone.

\medskip\noindent\emph{The bounded case.}
For the remaining assertions, we construct a continuous reduction that
avoids the unbounded functions $x\mapsto 1/d(x,K)$.
Put $M=\overline X^{\,P}$, so that $M$ is Polish and $D$ is dense in $M$.
The set $X$ remains $\PiC^1_1$-complete in $M$. Indeed, it is
coanalytic and non-Borel in $M$. Choose $u\in M\setminus X$ and let
$b:P\to M$ equal the identity on $M$ and have constant value $u$
on $P\setminus M$. The map $b$ is Borel and satisfies
$b^{-1}(X)=X$. Composing continuous reductions to $X\subset P$
with $b$ yields Borel reductions to $X\subset M$; hence
\cite{K97} gives continuous $\PiC^1_1$-completeness in $M$.

Apply Lemma~\ref{lem:delete} in $M$. Thus
$W_0=M\setminus D$ is Polish and $A_0=M\setminus X$ is
$\Sig^1_1$-complete in $W_0$.
The original propagation lemma is due to Kechris--Louveau--Woodin
\cite[Lemma~1]{KLW}, under compact zero-dimensional hypotheses;
the form for arbitrary Polish ambient spaces quoted here is
\cite[Lemma~4.2]{AM}.
By \cite[Lemma~4.2(2)]{AM}, the set
$\Kc(A_0)\subseteq\Kc(W_0)$ is $\PiC^1_2$-hard.
To verify the requisite continuous hardness of
$C_D^{[-1,1]}(X)$, let $Z$ be an arbitrary zero-dimensional Polish
space and $B\in\PiC^1_2(Z)$. There is a continuous map
\[
 t\longmapsto K_t\in\Kc(W_0)
 \quad\text{such that}\quad
 t\in B\ \Longleftrightarrow\ K_t\subseteq A_0.
\]
Fix a bounded compatible metric $d$ on $M$ and let $d_H$ denote its
Hausdorff metric on nonempty compact sets.

For every $n\ge1$ construct finite nonempty sets
$E_n^+(t),E_n^-(t)\subset D$, locally constant in $t\in Z$,
such that all $E_n^\pm(t)$ are pairwise disjoint, and
\begin{equation}\label{eq:boundednets}
 d_H(E_n^+(t),K_t)<2^{-n},\qquad
 d_H(E_n^-(t),K_t)<2^{-n}
 \qquad(t\in Z).
\end{equation}
Here is the inductive construction. At stage $n$, suppose the
preceding finite sets have been chosen locally constantly.
For each $t$, every neighborhood of every point of $K_t\subset M\setminus D$
contains infinitely many points of $D$. Hence one can choose two
finite $2^{-n}$-nets in $D$ for $K_t$, disjoint from one another and
from all preceding choices, with the strict Hausdorff estimates
in~\eqref{eq:boundednets}. Continuity of $t\mapsto K_t$ and local
constancy of previous choices make these estimates and disjointness
valid throughout an open neighborhood of $t$. As $Z$ is zero-dimensional
and second countable, this open cover admits a countable pairwise
disjoint clopen refinement; defining the new sets constantly on
its members completes the induction.

Let
\[
 \Omega=\{(t,x)\in Z\times M:x\notin K_t\},\qquad
 G^\pm=\bigcup_{n\ge1}\{(t,d):d\in E_n^\pm(t)\}.
\]
Since $\Omega$ is a subspace of the metrizable space $Z\times M$, it is metrizable and hence normal.
For fixed $n$, the graphs of $E_n^\pm$ are closed in $Z\times M$
by local constancy. They are locally finite as a family in $\Omega$:
if $(t_0,x_0)\in\Omega$, then $d(x_0,K_{t_0})>0$.
More precisely, there exist $\delta>0$ and a neighborhood $U$ of
$(t_0,x_0)$ such that $d(x,K_t)\ge\delta$ for all $(t,x)\in U$.
On the other hand, $d(d',K_t)<2^{-n}$ whenever
$d'\in E_n^\pm(t)$; thus, for all sufficiently large $n$,
the corresponding graphs do not meet $U$.
Consequently, $G^+$ and $G^-$ are disjoint closed subsets of $\Omega$.
Tietze's extension theorem yields a continuous function
$F:\Omega\to[-1,1]$ with $F|_{G^+}=1$ and $F|_{G^-}=-1$.
Since $K_t\cap D=\varnothing$, we may define
\[
 v:Z\longrightarrow[-1,1]^D,\qquad
 v(t)(a)=F(t,a)\quad(a\in D).
\]
The map $v$ is continuous, coordinate by coordinate.
If $t\in B$, then $K_t\cap X=\varnothing$, and
$F(t,\cdot)|_X$ is a bounded continuous extension of $v(t)$.
If $t\notin B$, choose $x\in K_t\cap X$.
The estimates~\eqref{eq:boundednets} give sequences
$d_n^\pm\in E_n^\pm(t)$ converging to $x$; yet
$v(t)(d_n^+)=1$ and $v(t)(d_n^-)=-1$ for every $n$.
Thus no continuous extension to $x$ exists. Therefore
\[
 v^{-1}(C_D^{[-1,1]}(X))=B.
\]
This proves $\PiC^1_2$-hardness in the stated continuous sense.
The same map followed by the inclusion $[-1,1]^D\hookrightarrow\R^D$
proves hardness for $C_D^*(X)$.
For the upper bounds, observe that
\[
 C_D^{[-1,1]}(X)=\CD(X)\cap[-1,1]^D,\qquad
 C_D^*(X)=\CD(X)\cap\bigcup_{m\ge1}[-m,m]^D.
\]
Both sets are $\PiC^1_2$ by the already established upper bound
for $\CD(X)$ and the closure properties of this projective class.
This completes the proof.
\end{proof}

\begin{proof}[Proof of Theorem~\ref{thm:coanalytic}]
Choose a countable dense subset $D$ of $X$. By
Proposition~\ref{prop:tracecomplete} and \cite[Theorem~3]{Mi},
there are condensations
\[
 q:\CD(X)\longrightarrow Q,\qquad
 q^*:C_D^*(X)\longrightarrow Q.
\]
Composing with restriction to $D$ gives condensations onto $Q$
from both $\Cp(X)$ and $C_p^*(X)$.

The set $X$ cannot be compact, since it is $\PiC^1_1$-complete,
and hence non-Borel in $P$. Being metrizable and noncompact,
$X$ is not pseudocompact. Proposition~\ref{prop:stabilize}
therefore yields a condensation $\Cp(X)\to\ell_2$.
Moreover, $X$ is nondiscrete: a discrete subspace of the
second-countable space $P$ would be countable and therefore Borel.
The construction establishing the topological absorption
\eqref{eq:bounded-absorption} in the proof of
Theorem~\ref{thm:analytic} uses only metrizability and
nondiscreteness, and hence applies to this $X$ as well:
\[
 C_p^*(X)\cong C_p^*(X)\times\R^{\N}.
\]
Another application of Proposition~\ref{prop:stabilize} gives
$C_p^*(X)\to\ell_2$.
Only the $\PiC^1_2$ case of Michalewski's theorem is used;
all conclusions hold in ZFC.
\end{proof}

The canonical example of well-founded trees is treated in Example~\ref{ex:trees}; its non-$\sigma$-compactness shows explicitly that Theorem~\ref{thm:coanalytic} goes beyond the classical case.

\begin{corollary}\label{cor:convex}
Suppose that $X$ satisfies the hypothesis of Theorem~\ref{thm:analytic} or Theorem~\ref{thm:coanalytic}. Then $\Cp(X)$ admits a condensation onto every separable non-locally compact closed convex subset $C$ of a Fr\'echet space. In particular, it condenses onto every infinite-dimensional separable Banach space. The same conclusions hold for $C_p^*(X)$ if $X$ satisfies the hypotheses of Theorem~\ref{thm:coanalytic}, or those of Theorem~\ref{thm:analytic} and is nondiscrete.
\end{corollary}
\begin{proof}
By \cite[Theorem~1]{BC}, $C$ is homeomorphic to $\ell_2$. Compose such a homeomorphism with the appropriate condensation above. An infinite-dimensional Banach space is not locally compact and is a closed convex subset of itself.
\end{proof}

For Banach targets, the conclusion follows directly from the Anderson--Kadec theorem \cite{A66,Kad67}: every infinite-dimensional separable Banach space is homeomorphic to $\ell_2$ in its norm topology.

None of the existence results asserts linearity. The following elementary fact is classical. For example, every continuous linear map from $\Cp(X)$ into a normed space has finite-dimensional range. Indeed, continuity at zero yields a finite $F\subseteq X$ such that all functions vanishing on $F$ are mapped into a bounded ball after arbitrary scalar multiplication; their images must therefore be zero. The map factors through restriction to $F$. Thus a condensation onto an infinite-dimensional normed space in this paper is necessarily nonlinear. For the stronger assertion that every sequentially continuous linear map from $\Cp(X)$ into a weak Banach space has finite-dimensional range, see K\k{a}kol--Leiderman--Michalak \cite[preprint, Theorem~1.5]{KLM}; the theorem number refers to the preprint version listed in the bibliography.

\section{Local Borel regularity and scalar evaluations}

The results of this section apply to both $C_p(X)$ and $C_p^*(X)$.
For a separable metrizable space $X$, fix one of these two spaces
and denote it by $Z_X$. For each subspace $M\subseteq X$, we write
$Z_M=C_p(M)$ or $C_p^*(M)$, respectively, and for a countable dense
$D\subseteq M$ put
\[
 T_D(M)=\{f\restr D:f\in Z_M\}.
\]
Thus $T_D(M)$ is either $C_D(M)$ or $C_D^*(M)$.
We prove Theorem~\ref{thm:inverse} in the stronger form where $Y$
is any topological space such that $(Y,\mathcal B(Y))$ is a standard
Borel space.

\begin{proof}[Proof of Theorem~\ref{thm:inverse}]
Suppose first that $X$ is $\sigma$-compact. By
\eqref{eq:standard} and \eqref{eq:standard-bounded},
$Z_X$ has a standard Borel structure. The continuous bijection
$\Phi$ is therefore a Borel bijection between standard Borel spaces,
and the Lusin--Souslin theorem \cite[Corollary~15.2]{K95}
shows that its inverse is Borel. Hence (i)$\Rightarrow$(ii),
while (ii)$\Rightarrow$(iii) is immediate.

Assume (iii) and put $O=\Phi^{-1}(U)$, a nonempty open subset of $Z_X$.
Fix $f_0\in O$, a finite $F\subseteq X$, and $\varepsilon>0$ with
\[
 f_0+V\subseteq O,\qquad
 V=\{h\in Z_X: |h(x)|<\varepsilon\ (x\in F)\}.
\]
Choose a countable dense $D\subseteq X$ containing $F$, and let $r_D$
denote restriction. The map
\[
 r_D\circ\Phi^{-1}\restr U:U\longrightarrow\R^D
\]
is a Borel injection. Since $U$ is standard Borel, the
Lusin--Souslin theorem gives the Borel set
$B=r_D(O)\subseteq\R^D$. As $F\subseteq D$,
\[
 r_D(f_0+V)=
 B\cap\{a\in\R^D:|a(x)-f_0(x)|<\varepsilon\ (x\in F)\}.
\]
Thus $r_D(V)$ is Borel. Because $V$ is an absorbing neighborhood
of zero in the topological vector space $Z_X$,
\begin{equation}\label{eq:absorbBorel}
 T_D(X)=\bigcup_{n\ge1}n\,r_D(V)
\end{equation}
is Borel in $\R^D$. By the unbounded or bounded version
of Dobrowolski--Marciszewski's theorem
\eqref{eq:DM} or \eqref{eq:DM-bounded}, respectively,
$X$ is $\sigma$-compact if it is nondiscrete. If $X$ is discrete,
it is countable and therefore $\sigma$-compact. This proves
(iii)$\Rightarrow$(i).
\end{proof}

\begin{corollary}\label{cor:standardtarget}
Let $X$ be a separable metrizable space, let $E$ be a separable
Banach space, and let $Y$ be either $(E,w)$ or $(E^*,w^*)$.
If $Z_X$ is either $C_p(X)$ or $C_p^*(X)$ and
$\Phi:Z_X\to Y$ is a condensation, then conditions
(i)--(iii) in Theorem~\ref{thm:inverse} are equivalent.
\end{corollary}
\begin{proof}
Since $E$ is separable, the weak and norm Borel $\sigma$-algebras
on $E$ coincide. Moreover, $E^*$ is the countable union of
weak-star compact metrizable balls. Thus both targets carry standard
Borel structures, and the strengthened form of
Theorem~\ref{thm:inverse} applies.
\end{proof}

We can locate the failure of Borel measurability in scalar coordinates.
For $x\in X$ put $e_x(f)=f(x)$.

\begin{proposition}\label{prop:scalar}
Let $X$ be separable metrizable, let $Y$ be a topological space such
that $(Y,\mathcal B(Y))$ is standard Borel, and let
$\Phi:Z_X\to Y$ be a condensation, with
$Z_X=C_p(X)$ or $C_p^*(X)$.
For every nonempty open $U\subseteq Y$, the set
\[
 M_U=M_\Phi(U)=\{x\in X:e_x\circ\Phi^{-1}\restr U
 \text{ is Borel measurable}\}
\]
is closed and $\sigma$-compact. If $X$ is not $\sigma$-compact,
its complement $V_U=X\setminus M_U$ is nonempty and open, and
$e_x\circ\Phi^{-1}\restr U$ is non-Borel for every $x\in V_U$.
In particular, every countable dense subset of $X$ contains such a coordinate.
\end{proposition}
\begin{proof}
Suppose $x_j\in M_U$ and $x_j\to x$. For each $y\in U$,
continuity of $\Phi^{-1}y$ yields
\[
 (\Phi^{-1}y)(x)=\lim_j(\Phi^{-1}y)(x_j).
\]
A pointwise limit of Borel real-valued functions is Borel;
hence $M_U$ is closed. Put $M=M_U$.

The restriction $r_M:Z_X\to Z_M$ is an open continuous surjection.
Indeed, $M$ is closed in the metrizable space $X$. Every continuous
function on $M$ extends to $X$ by the Tietze theorem; if it is bounded,
we may take a bounded extension. To see openness, let a basic pointwise
neighborhood of $f\in Z_X$ be specified on a finite $F\subset X$.
Any function $g\in Z_M$ satisfying the conditions on $F\cap M$ may be
assigned the values $f(x)$ at the finitely many points of $F\setminus M$.
This defines a continuous function on the closed set $M\cup F$, bounded
when $Z_X=C_p^*(X)$; Tietze's theorem extends it to a member of $Z_X$.
Thus the image of the basic neighborhood is exactly the neighborhood
of $f|_M$ determined by $F\cap M$. For the Tietze--Urysohn theorem,
see \cite[Theorem~2.1.8]{Eng}.

Let $O=\Phi^{-1}(U)$ and $W=r_M(O)$; then $W$ is a nonempty open
subset of $Z_M$. If $M=\varnothing$ or $M$ is discrete, it is
countable (or empty) and thus $\sigma$-compact. Otherwise choose
$h_0\in W$, a finite $F\subseteq M$, and $\varepsilon>0$ such that
\[
 h_0+V\subseteq W,\qquad
 V=\{h\in Z_M:|h(x)|<\varepsilon\ (x\in F)\}.
\]
Choose a countable dense $D\subseteq M$ containing $F$.
By the definition of $M_U$, the map
\[
 G:U\to\R^D,\qquad
 G(y)=\bigl((\Phi^{-1}y)(d)\bigr)_{d\in D}
\]
is Borel. Its image $B=r_D(W)=G(U)$ is analytic, since $U$ is
standard Borel. We do not require $G$ to be injective.
As $F\subseteq D$, the equality
\[
 r_D(h_0+V)=B\cap
 \{a\in\R^D:|a(x)-h_0(x)|<\varepsilon\ (x\in F)\}
\]
shows that $r_D(V)$ is analytic. Since $V$ is absorbing,
\[
 T_D(M)=\bigcup_{n\ge1}n\,r_D(V)
\]
is analytic. The appropriate equivalence
\eqref{eq:DM} or \eqref{eq:DM-bounded} shows that $M$ is
$\sigma$-compact. When $X$ is not $\sigma$-compact,
$M\ne X$; the remaining conclusions follow from closedness
and density.
\end{proof}

\begin{corollary}\label{cor:densebad}
Under the hypotheses of Proposition~\ref{prop:scalar}, suppose in
addition that no nonempty open subspace of $X$ is $\sigma$-compact.
Then $X\setminus M_U$ is open and dense for every nonempty
open $U\subseteq Y$. This applies in particular to
$X=\N^{\N}$ and $X=\ell_2$.
\end{corollary}
\begin{proof}
An open subspace of a $\sigma$-compact metrizable space is
$\sigma$-compact. Thus the closed $\sigma$-compact set $M_U$
cannot have nonempty interior in $X$. The assertions about
$\N^{\N}$ and $\ell_2$ follow from the Baire category theorem,
since no nonempty open subset of either is $\sigma$-compact.
\end{proof}

\begin{corollary}\label{cor:combined}
Let $X$ be analytic metrizable and not $\sigma$-compact, or let
$X$ be a coanalytic-complete subspace of a Polish space.
Then both $C_p(X)$ and $C_p^*(X)$ admit condensations onto $\ell_2$;
no such condensation has a Borel inverse on any nonempty open subset
of $\ell_2$. The scalar conclusion of Proposition~\ref{prop:scalar}
holds for every such condensation.
\end{corollary}
\begin{proof}
Existence follows from Theorems~\ref{thm:analytic} and
\ref{thm:coanalytic}. An analytic metrizable non-$\sigma$-compact
space cannot be discrete, because any separable discrete metric space
is countable. A coanalytic-complete set is likewise not $\sigma$-compact,
being non-Borel in its ambient Polish space. Apply
Theorem~\ref{thm:inverse} and Proposition~\ref{prop:scalar}.
\end{proof}

\begin{corollary}\label{cor:commonexception}
Let $X$ be separable metrizable, let $Y$ be a topological space with
a standard Borel structure and a countable $\pi$-base, and let
$\Phi:Z_X\to Y$ be a condensation, where
$Z_X=C_p(X)$ or $C_p^*(X)$. Then
\[
 R_\Phi=\{x\in X:e_x\circ\Phi^{-1}
 \text{ is Borel on some nonempty open subset of }Y\}
\]
is $\sigma$-compact. If no nonempty open subspace of $X$ is
$\sigma$-compact, then $X\setminus R_\Phi$ is a dense $G_\delta$
subset of $X$. For every $x\in X\setminus R_\Phi$,
the scalar inverse coordinate is non-Borel on every nonempty
open subset of $Y$.
\end{corollary}
\begin{proof}
Let $(U_n)_{n\in\N}$ be a countable $\pi$-base of nonempty
open subsets of $Y$. The restriction of a Borel function to an open
subset is Borel, so
\begin{equation}\label{eq:commonexception}
 R_\Phi=\bigcup_{n\in\N}M_\Phi(U_n).
\end{equation}
Proposition~\ref{prop:scalar} makes each term closed and
$\sigma$-compact, hence $R_\Phi$ is $\sigma$-compact and $F_\sigma$ in $X$.
If it contained a nonempty open $O\subseteq X$, then $O$,
as an open subset of the $\sigma$-compact metrizable space $R_\Phi$,
would be $\sigma$-compact, contrary to the additional hypothesis.
The last assertion follows by definition of $R_\Phi$.
\end{proof}

\begin{proposition}[Continuous inverse coordinates for bounded functions]
\label{prop:finite-continuity}
Let $X$ be a Tychonoff space, let $Y$ be a Polish space, and
let $\Phi:C_p^*(X)\to Y$ be a condensation. For every nonempty
open set $U\subseteq Y$, the set
\[
 A_U=\{x\in X:e_x\circ\Phi^{-1}\restr U\text{ is continuous}\}
\]
is finite.
\end{proposition}
\begin{proof}
For each $m\ge1$, set
\[
 F_m=\{y\in U:| (\Phi^{-1}y)(a)|\le m\ (a\in A_U)\}.
\]
Since all scalar functions involved are continuous on $U$,
$F_m$ is closed in $U$. As each $\Phi^{-1}y$ is bounded
on $X$, we have $U=\bigcup_m F_m$. The nonempty open subspace
$U$ of the Polish space $Y$ is a Baire space, so some $F_m$
contains a nonempty open subset $W$ of $U$. Choose $f_0\in\Phi^{-1}(W)$
and a basic pointwise neighborhood $f_0+V\subseteq\Phi^{-1}(W)$,
where $V$ imposes restrictions on a finite set $F\subseteq X$.
If $a\in A_U\setminus F$, complete regularity gives a bounded
continuous function $h:X\to[0,1]$ satisfying $h(a)=1$ and
$h|_F=0$. Then $f_0+th$ belongs to $f_0+V$ for every
$t\in\R$, but $|(f_0+th)(a)|>m$ for a suitable $t$, contrary
to the definition of $F_m$. Thus $A_U\subseteq F$ is finite.
\end{proof}

\section{Realization of the regular coordinates on the Baire space}\label{sec:realization}

We prove Theorem~\ref{thm:realization}. Throughout this section it is convenient to use the model $\mathcal B=\mathbb Z^{\N}$ of the Baire space, with the product of the discrete topologies. A coordinatewise bijection between $\N$ and $\mathbb Z$ transports all statements to $\N^{\N}$. For a finite word $s$ over $\mathbb Z$, write $[s]=\{x\in\mathcal B:x\restr |s|=s\}$, and use $s^-$ for its immediate predecessor when $s$ is nonempty.

Let $A$ be a proper closed subset of $\mathcal B$. If $A\ne\varnothing$, let $\mathcal C_A$ consist of the words $s$ such that
\[
 [s]\cap A=\varnothing,\qquad [s^-]\cap A\ne\varnothing.
\]
If $A=\varnothing$, set $\mathcal C_A=\{\varnothing\}$ and $[\varnothing]=\mathcal B$. The cylinders $[s]$, $s\in\mathcal C_A$, are pairwise disjoint and partition $\mathcal B\setminus A$. We shall repeatedly use the following observation: if $a\in A$ and a cylinder from this partition meets $[a\restr m]$, then it is contained in $[a\restr m]$. Indeed, the alternative inclusion would put $a$ in a cylinder disjoint from $A$. This observation controls continuity at the boundary $A$.

Put
\[
 H_A=\{f\in\Cp(\mathcal B):f\restr A=0\}.
\]
For the empty set we use $\Cp(\varnothing)=\{0\}$.

\begin{lemma}\label{lem:relativegeometry}
Let $A\subsetneq\mathcal B$ be closed. There is a continuous linear extension operator $E:\Cp(A)\to\Cp(\mathcal B)$ such that the map
\begin{equation}\label{eq:relative-split}
 \begin{aligned}
 \mathcal S_A:\Cp(\mathcal B)&\longrightarrow\Cp(A)\times H_A,\\
 f&\longmapsto\bigl(f\restr A,\,f-E(f\restr A)\bigr)
 \end{aligned}
\end{equation}
is a linear homeomorphism.
There are closed sets $\mathcal B_0,\mathcal B_1$ covering $\mathcal B$, with intersection $A$, and homeomorphisms $j_i:\mathcal B\to\mathcal B_i$ fixing $A$ pointwise, for which
\begin{equation}\label{eq:relative-double}
 J:H_A\longrightarrow H_A\times H_A,
 \qquad J(k)=(k\circ j_0,k\circ j_1),
\end{equation}
is a linear homeomorphism.
\end{lemma}
\begin{proof}
Suppose first that $A\ne\varnothing$. For each $s\in\mathcal C_A$ choose $a_s\in A\cap[s^-]$. Define $r(a)=a$ for $a\in A$ and $r(x)=a_s$ for $x\in[s]$. This is a retraction onto $A$. It is locally constant off $A$. If $x\in[a\restr m]\setminus A$ belongs to $[s]$, then $|s|>m$ and $a_s\in[a\restr m]$. Thus $r$ is continuous at every $a\in A$ as well. Set $E(g)=g\circ r$. It is continuous for the pointwise topologies, and the inverse of \eqref{eq:relative-split} is $(g,k)\mapsto E(g)+k$. When $A=\varnothing$, take $E=0$ and the same conclusion holds.

For $i\in\{0,1\}$, let $\mathcal B_i$ consist of $A$ together with, in every $[s]$ of the partition, the points whose first coordinate after $s$ has parity $i$. The complement of $\mathcal B_i$ is a union of clopen cylinders, so $\mathcal B_i$ is closed. Define $j_i$ to be the identity on $A$ and, on each partition cylinder, by
\[
 j_i\bigl(s^\frown(n,z_2,z_3,\ldots)\bigr)
   =s^\frown(2n+i,z_2,z_3,\ldots),\qquad n\in\mathbb Z.
\]
This is a bijection from $\mathcal B$ onto $\mathcal B_i$. It and its inverse preserve the partition cylinders; the observation preceding the lemma proves their continuity at $A$. Elsewhere continuity is immediate.

Given $u,v\in H_A$, define $k$ on $\mathcal B_0$ as $u\circ j_0^{-1}$ and on $\mathcal B_1$ as $v\circ j_1^{-1}$. The definitions agree on $A$, where both vanish. The finite closed-cover pasting lemma makes $k$ continuous. This proves surjectivity of $J$, and injectivity follows because the two closed sets cover $\mathcal B$. Each coordinate of $J$ and of its inverse is an evaluation at a fixed point, proving pointwise continuity.
\end{proof}

\begin{lemma}\label{lem:relative-separation}
Let $A\subseteq\mathcal B$ be closed, and let $S\subseteq\mathcal B$ be $\sigma$-compact with $A\subseteq S$. There is a homeomorphism $h:\mathcal B\to\mathcal B$ such that $h\restr A=\id_A$ and
\begin{equation}\label{eq:relative-disjoint}
 S\cap h(S)=A.
\end{equation}
\end{lemma}
\begin{proof}
Since $\mathcal B$ is not $\sigma$-compact \cite[Exercise~4.11]{K95}, $A$ is proper and the partition above is available. Identify each $[s]$ with $\mathbb Z^{\N}$ by deleting its fixed prefix, and let $S_s$ be the image of $S\cap[s]$. It is $\sigma$-compact, since $[s]$ is closed. If $S_s=\bigcup_n K_n$ with all $K_n$ compact, then
\[
 S_s-S_s=\bigcup_{m,n}(K_m-K_n)
\]
is $\sigma$-compact. It therefore cannot equal $\mathbb Z^{\N}$. Choose $t_s\in\mathbb Z^{\N}\setminus(S_s-S_s)$; then $S_s\cap(S_s+t_s)=\varnothing$.

Set $h(a)=a$ on $A$ and $h(s^\frown z)=s^\frown(z+t_s)$ on each partition cylinder. The inverse uses $-t_s$. Both maps are continuous on each cylinder and preserve every cylinder; hence both are continuous at $A$ by the same boundary observation. The required intersection identity follows cylinder by cylinder, together with $h\restr A=\id_A$.
\end{proof}

\begin{lemma}\label{lem:kernel-condensation}
For every proper closed $A\subseteq\mathcal B$, the space $H_A$ admits a condensation onto $\ell_2$.
\end{lemma}
\begin{proof}
Choose a countable dense $D\subseteq\mathcal B$ with $D\cap A$ dense in $A$, and put $H_D=\{f\restr D:f\in H_A\}$. Then
\begin{equation}\label{eq:kernel-traces}
 H_D=C_D(\mathcal B)\cap
 \{u\in\R^D:u(d)=0\text{ for all }d\in D\cap A\}.
\end{equation}
The second set is closed, and $C_D(\mathcal B)$ is coanalytic by \cite[Lemma~2.3]{AM}. Hence $H_D$ is coanalytic.

Choose a nonempty clopen cylinder $V\subseteq\mathcal B\setminus A$, and write $D_V=D\cap V$. Extension by zero defines a continuous map $\iota:\R^{D_V}\to\R^D$ satisfying
\[
 \iota^{-1}(H_D)=C_{D_V}(V).
\]
Indeed, a continuous function on the clopen set $V$ extends continuously by zero off $V$, and conversely a continuous extension of $\iota(u)$ restricts to an extension of $u$ on $V$. The trace space $C_{D_V}(V)$ is $\PiC^1_1$-complete by \cite[Theorem~3.3]{AM}, since $V\cong\mathcal B$. Thus $H_D$ is $\PiC^1_1$-complete. Michalewski's theorem \cite[Theorem~3]{Mi} gives a condensation $H_D\to Q$. Restriction $H_A\to H_D$ is a condensation, so $H_A$ condenses onto $Q$.

To obtain stabilization, partition $V$ into countably many nonempty clopen cylinders $V_n$, and choose $x_n\in V_n$. This family is locally finite in $\mathcal B$: a point in $V$ has its own cylinder as a neighborhood, and a point outside $V$ has the neighborhood $\mathcal B\setminus V$. The maps
\[
 T:\R^{\N}\to H_A,\quad T(a)=\sum_n a_n\mathbf1_{V_n},
 \qquad r_0:H_A\to\R^{\N},\quad r_0(f)=(f(x_n))_n
\]
are continuous and $r_0T=\id$. Consequently $H_A\cong\ker r_0\times\R^{\N}$ and $H_A\cong H_A\times\R^{\N}$. Proposition~\ref{prop:stabilize} finishes the proof. Notice that this argument establishes the condensation for $H_A$ itself; it does not infer it merely from closedness of $H_A$ in $\Cp(\mathcal B)$.
\end{proof}

\begin{lemma}\label{lem:kernel-exceptional}
Let $A\subseteq\mathcal B$ be closed and $\sigma$-compact, and let $q:H_A\to\ell_2$ be a condensation. Then the set
\[
 S_q=\{x\in\mathcal B:e_x\circ q^{-1}
 \text{ is Borel on some nonempty open subset of }\ell_2\}
\]
is $\sigma$-compact and contains $A$.
\end{lemma}
\begin{proof}
Choose a Polish space $P_A$ and a condensation $b:\Cp(A)\to P_A$ whose inverse is Borel. If $A$ is finite, take $P_A=\R^{|A|}$ and the coordinate identification, including $P_A=\{0\}$ when $A=\varnothing$. If $A$ is infinite, take $P_A=\ell_2$, apply Proposition~\ref{prop:sigma}, and use Theorem~\ref{thm:inverse} for the Borel inverse.

Using the operator $E$ from Lemma~\ref{lem:relativegeometry}, define a condensation
\[
 F:\Cp(\mathcal B)\to P_A\times\ell_2,
 \qquad F(f)=\bigl(b(f\restr A),q(f-E(f\restr A))\bigr).
\]
Its inverse is
\begin{equation}\label{eq:auxiliary-inverse}
 F^{-1}(u,y)=E(b^{-1}u)+q^{-1}y.
\end{equation}
For each $x\in\mathcal B$, the first term in \eqref{eq:auxiliary-inverse}, evaluated at $x$, is Borel as a function of $u$. We claim that $S_q=R_F$, with the notation of Corollary~\ref{cor:commonexception}. If the $x$th coordinate of $q^{-1}$ is Borel on $W$, then the $x$th coordinate of $F^{-1}$ is Borel on $P_A\times W$. Conversely, if the latter coordinate is Borel on a nonempty open set, restrict to a nonempty open rectangle and fix its first variable. Equation~\eqref{eq:auxiliary-inverse} then makes the $x$th coordinate of $q^{-1}$ Borel on the second factor. This proves the claim. Corollary~\ref{cor:commonexception} makes $S_q$ $\sigma$-compact. Finally, $A\subseteq S_q$ because every member of $H_A$ vanishes on $A$.
\end{proof}

\begin{proof}[Proof of Theorem~\ref{thm:realization} for $C_p(\N^\N)$]
If a condensation as in the theorem exists, Proposition~\ref{prop:scalar}, applied to the whole range, makes $A$ closed and $\sigma$-compact. For the converse, transport $A$ to the model $\mathcal B=\mathbb Z^{\N}$ and retain the same notation. It is proper because $\mathcal B$ is not $\sigma$-compact.

By Lemma~\ref{lem:kernel-condensation}, fix a condensation $q:H_A\to\ell_2$. Lemma~\ref{lem:kernel-exceptional} makes $S=S_q$ $\sigma$-compact and gives $A\subseteq S$. Apply Lemma~\ref{lem:relative-separation} to choose $h$ fixing $A$ with $S\cap h(S)=A$. Define
\[
 q_h(k)=q(k\circ h),\qquad
 L(u,v)=(u+v,u-v),
\]
and use $J$ from \eqref{eq:relative-double} to form the condensation
\begin{equation}\label{eq:mixing-condensation}
 \Psi=(q\times q_h)\circ L\circ J:
 H_A\longrightarrow\ell_2\times\ell_2.
\end{equation}
Here $k\mapsto k\circ h$ and $L$ are linear homeomorphisms; in particular all factors in \eqref{eq:mixing-condensation} are continuous bijections.

We first verify that no coordinate of $\Psi^{-1}$ outside $A$ is Borel on any nonempty open subset of its range. Every $x\notin A$ has a unique representation $x=j_i(z)$ with $i\in\{0,1\}$ and $z\notin A$. Since $q_h^{-1}(w)=(q^{-1}w)\circ h^{-1}$ and
$L^{-1}(a,b)=((a+b)/2,(a-b)/2)$, we obtain
\begin{equation}\label{eq:mixed-evaluation}
 (\Psi^{-1}(y,w))(x)
 =\frac12\bigl((q^{-1}y)(z)+(-1)^i(q^{-1}w)(h^{-1}z)\bigr).
\end{equation}
Suppose this scalar function were Borel on a nonempty open set. That set contains a nonempty open rectangle $U\times W$. Fixing first $w\in W$ and then $y\in U$ in \eqref{eq:mixed-evaluation} shows, respectively, that $z\in S$ and $h^{-1}z\in S$. Thus $z\in S\cap h(S)=A$, a contradiction. On $A$ every coordinate of $\Psi^{-1}$ is identically zero.

Choose $b:\Cp(A)\to P_A$ as in the proof of Lemma~\ref{lem:kernel-exceptional}, and define
\begin{equation}\label{eq:final-relative-condensation}
 \widetilde\Phi:\Cp(\mathcal B)\longrightarrow
 P_A\times\ell_2\times\ell_2,
 \qquad
 \widetilde\Phi(f)=\bigl(b(f\restr A),\Psi(f-E(f\restr A))\bigr).
\end{equation}
By \eqref{eq:relative-split} this is a condensation. Its inverse satisfies
\[
 (\widetilde\Phi^{-1}(u,y,w))(x)
 =E(b^{-1}u)(x)+(\Psi^{-1}(y,w))(x).
\]
For $x\in A$ the second term is zero and the first is Borel on the whole range. For $x\notin A$, Borel measurability on any nonempty open set would, after passage to a product neighborhood and fixing $u$, make the corresponding coordinate of $\Psi^{-1}$ Borel on a nonempty open set, contradicting the preceding paragraph.

Finally, $P_A$ is either a finite-dimensional Euclidean space (possibly a singleton) or $\ell_2$. Thus $P_A\times\ell_2\times\ell_2$ is linearly homeomorphic to $\ell_2$. Compose \eqref{eq:final-relative-condensation} with such a homeomorphism and transport the domain back to $\N^{\N}$. Homeomorphisms of the target preserve both Borel measurability and the family of nonempty open sets. The resulting map $\Phi$ satisfies $M_\Phi(U)=A$ for every such $U$, as required.
\end{proof}

\begin{proof}[Proof of Theorem~\ref{thm:realization} for $C_p^*(\N^\N)$]
The necessity follows from the bounded case of
Proposition~\ref{prop:scalar}. For sufficiency, identify the
Baire space with $\mathcal B=\mathbb Z^\N$, and let $A\subseteq\mathcal B$
be closed and $\sigma$-compact. Since $\mathcal B$ is not
$\sigma$-compact, $A\ne\mathcal B$. Put
\[
 H_A^*=\{f\in C_p^*(\mathcal B):f\restr A=0\}.
\]
We first verify that the two decompositions from
Lemma~\ref{lem:relativegeometry} remain valid for bounded functions.
If $A\ne\varnothing$, the extension operator used there has the
form $E(g)=g\circ r$ for a retraction $r:\mathcal B\to A$;
if $A=\varnothing$, we take $E=0$. In either case it preserves
boundedness and satisfies $\|E(g)\|_\infty\le\|g\|_\infty$. The inverse of $J$
is defined by pasting two functions on the closed sets
$\mathcal B_0$ and $\mathcal B_1$; the pasted function has
supremum norm at most the maximum of the two norms. Hence
\begin{equation}\label{eq:bounded-relative-splits}
 C_p^*(\mathcal B)\cong C_p^*(A)\times H_A^*,
 \qquad H_A^*\cong H_A^*\times H_A^*.
\end{equation}
For $A=\varnothing$ the first factor is a singleton, as usual.

\emph{Condensation of $H_A^*$ onto $\ell_2$.}
Choose a countable dense $D\subseteq\mathcal B$ such that
$D\cap A$ is dense in $A$, and put
$H_D^*=\{f\restr D:f\in H_A^*\}$. Then
\[
 H_D^*=C_D^*(\mathcal B)\cap
 \{u\in\R^D:u(d)=0\ (d\in D\cap A)\}.
\]
The set $C_D^*(\mathcal B)$ is coanalytic by
\cite[Lemma~2.3]{AM} and its bounded-trace consequence,
while the second set is closed; thus $H_D^*$ is coanalytic.
Choose a nonempty clopen cylinder $V\subseteq\mathcal B\setminus A$
and put $D_V=D\cap V$. Extension by zero gives a continuous map
\[
 \iota:[-1,1]^{D_V}\longrightarrow\R^D
\]
such that
\[
 \iota^{-1}(H_D^*)=
 \{f\restr D_V:f\in C(V,[-1,1])\}.
\]
The right-hand side is $\PiC^1_1$-complete by
\cite[Theorem~3.3]{AM}, since $V\cong\N^\N$ is not
$\sigma$-compact. Hence $H_D^*$ is $\PiC^1_1$-complete.
By \cite[Theorem~3]{Mi} and restriction to $D$,
$H_A^*$ admits a condensation onto the Hilbert cube $Q$.

To pass from $Q$ to $\ell_2$ without introducing unbounded functions,
choose a nontrivial convergent sequence $S$ with its limit inside $V$.
The compact set $S$ is closed in $V\cong\mathcal B$ and is a retract
of $V$, by the same clopen-cylinder construction used for $A$
in Lemma~\ref{lem:relativegeometry}. If $r:V\to S$ is such a
retraction, the operator
\[
 E_S:C_p(S)\longrightarrow H_A^*,\qquad
 E_S(g)(x)=
 \begin{cases}g(r(x)),&x\in V,\\0,&x\notin V,\end{cases}
\]
is a continuous linear right inverse of restriction to $S$.
It preserves boundedness because $S$ is compact. Consequently
\[
 H_A^*\cong\ker r_S\times C_p(S).
\]
By \cite[Theorem~6.2]{DM}, $C_p(S)\cong\sigma^\N$,
and $\sigma^\N\cong\sigma^\N\times\R^\N$.
Thus $H_A^*\cong H_A^*\times\R^\N$,
and Proposition~\ref{prop:stabilize} gives a condensation
\begin{equation}\label{eq:bounded-kernel-q}
 q:H_A^*\longrightarrow\ell_2.
\end{equation}

\emph{The exceptional coordinates.}
Choose a countable dense $D_A\subseteq A$ (empty if $A=\varnothing$),
and let $T_A=C_{D_A}^*(A)$.
By \eqref{eq:DM-bounded}, or directly if $A$ is discrete,
$T_A$ is Borel in $\R^{D_A}$.
The restriction $b:C_p^*(A)\to T_A$ is a condensation
with Borel inverse, by the bounded version of
Lemma~\ref{lem:traceborel}.
This choice is essential for an infinite discrete $A$:
then $C_p^*(A)$ is $\sigma$-compact and cannot condense onto $\ell_2$.
Using $E$ in \eqref{eq:bounded-relative-splits}, form
\[
 F:C_p^*(\mathcal B)\longrightarrow T_A\times\ell_2,
 \qquad F(f)=\bigl(b(f\restr A),q(f-E(f\restr A))\bigr).
\]
This is a condensation, and its inverse satisfies
\[
 F^{-1}(u,y)=E(b^{-1}u)+q^{-1}y.
\]
For every $x\in\mathcal B$, the first summand evaluated at $x$
is a Borel function of $u$. Since $T_A\times\ell_2$ is a
second-countable topological space with a standard Borel structure,
Corollary~\ref{cor:commonexception} applies. Exactly as in
Lemma~\ref{lem:kernel-exceptional}, it shows that
\[
 S_q=\{x\in\mathcal B:e_x\circ q^{-1}
 \text{ is Borel on some nonempty open subset of }\ell_2\}
\]
is $\sigma$-compact and contains $A$.
The equality of exceptional-coordinate sets is checked by restricting
to an open rectangle in $T_A\times\ell_2$ and then fixing its first
variable; the converse follows by taking the product with an open
set in $T_A$.

Apply Lemma~\ref{lem:relative-separation} to obtain a homeomorphism
$h:\mathcal B\to\mathcal B$, fixing $A$ pointwise, with
$S_q\cap h(S_q)=A$. Define $q_h(k)=q(k\circ h)$ and
$L(u,v)=(u+v,u-v)$. Using the bounded version of $J$ from
\eqref{eq:bounded-relative-splits}, put
\[
 \Psi=(q\times q_h)\circ L\circ J:
 H_A^*\longrightarrow\ell_2\times\ell_2.
\]
For $x=j_i(z)\notin A$, the evaluation of $\Psi^{-1}$ is
\[
 (\Psi^{-1}(y,w))(x)=\tfrac12\bigl(
 (q^{-1}y)(z)+(-1)^i(q^{-1}w)(h^{-1}z)\bigr).
\]
If this function were Borel on a nonempty open rectangle,
fixing each variable in turn would give
$z\in S_q\cap h(S_q)=A$, a contradiction.
For $x\in A$ the same coordinate is identically zero.
Hence the condensation
\[
 \widetilde\Phi:C_p^*(\mathcal B)\longrightarrow
 T_A\times\ell_2\times\ell_2,\qquad
 \widetilde\Phi(f)=
 \bigl(b(f\restr A),\Psi(f-E(f\restr A))\bigr)
\]
has globally Borel inverse coordinates precisely on $A$,
while every coordinate outside $A$ fails to be Borel
on every nonempty open subset of the range.

\emph{The Hilbert target.}
The space $T_A\times\ell_2$ is Borel in a Polish space
and is not $\sigma$-compact (it contains a closed copy of $\ell_2$).
By Pytkeev's theorem \cite{Py}, it admits a condensation
$c_0:T_A\times\ell_2\to Q$.
The map
\[
 c=c_0\times\id_{\ell_2}:
 T_A\times\ell_2\times\ell_2
 \longrightarrow Q\times\ell_2\cong\ell_2
\]
is a condensation. Its inverse is Borel by Lusin--Souslin:
both domain and range are standard Borel spaces.
Thus composing with $c$ preserves the Borel inverse
coordinates on $A$. Conversely, if an inverse coordinate outside
$A$ became Borel on a nonempty open subset of the new range,
composition with the continuous map $c$ would make it Borel
on a nonempty open subset of the preceding range, a contradiction.
This gives the required condensation $C_p^*(\mathcal B)\to\ell_2$.
\end{proof}

\begin{corollary}\label{cor:allbad}
For each $Z=\Cp(\N^\N)$ and $Z=C_p^*(\N^\N)$, there is a
condensation $\Phi:Z\to\ell_2$ such that for every $x\in\N^\N$
and every nonempty open $U\subseteq\ell_2$,
the scalar map $e_x\circ\Phi^{-1}\restr U$ is non-Borel.
\end{corollary}
\begin{proof}
Take $A=\varnothing$ in Theorem~\ref{thm:realization}.
\end{proof}

\begin{corollary}\label{cor:finite-regular}
For every finite $A\subseteq\N^\N$ and for each
$Z=\Cp(\N^\N)$ or $Z=C_p^*(\N^\N)$, there is a condensation
$\Phi:Z\to\ell_2$ such that $e_a\circ\Phi^{-1}$ is continuous
for every $a\in A$, whereas $e_x\circ\Phi^{-1}$ is non-Borel
on every nonempty open subset of $\ell_2$ for every $x\notin A$.
\end{corollary}
\begin{proof}
In the unbounded case, take the coordinate identification
$b:\Cp(A)\to\R^{|A|}$ in \eqref{eq:final-relative-condensation}.
For the bounded case, the same coordinate identification is
$b:C_p^*(A)\to T_A=\R^{|A|}$. In both constructions, the target
before its final identification with $\ell_2$ is
$\R^{|A|}\times\ell_2\times\ell_2$, which is linearly
homeomorphic to $\ell_2$. Each inverse coordinate at $a\in A$
is a coordinate projection on the first factor, hence continuous.
The assertions outside $A$ were established in the two proofs
of Theorem~\ref{thm:realization}.
\end{proof}

Theorem~\ref{thm:realization} proves the sharpness of
Proposition~\ref{prop:scalar} for both $C_p$ and $C_p^*$ over
the Baire space, simultaneously over all nonempty open subsets
of the target. This is a relative realization result, not an
explicit formula for a starting condensation: the maps $q$
still come from Michalewski's theorem. The geometric operations
transforming them into the required maps have been specified above.

The concrete examples below illustrate the scope of the existence theorems and of the inverse-regularity results. Each domain is separable metrizable and not $\sigma$-compact. The domains in Example~\ref{ex:baire} are analytic, so Theorem~\ref{thm:analytic} applies to them, whereas the nonanalytic domain in Example~\ref{ex:trees} is covered by Theorem~\ref{thm:coanalytic}.

\begin{example}\label{ex:baire}
Let $X$ be any infinite-dimensional separable Fr\'echet space or any of the spaces
\[
 \N^{\N},\quad \R\setminus\Q,\quad \Q^{\N},\quad \Q\times\N^{\N}.
\]
Then both $C_p(X)$ and $C_p^*(X)$ admit condensations onto
$\ell_2$. Moreover, no nonempty open subset of $X$ is
$\sigma$-compact.
\end{example}
\begin{proof}
All these spaces are analytic, so the first assertion follows from Theorem~\ref{thm:analytic}. Every nonempty open subset of each space contains a closed copy of the Baire space $\N^{\N}$. For $\Q^{\N}$ and $\R^{\N}$ this follows because $\N$ is a closed discrete subspace of both $\Q$ and $\R$; the cases of $\N^{\N}$, $\R\setminus\Q$, and $\Q\times\N^{\N}$ are immediate. Finally, every infinite-dimensional separable Fr\'echet space is homeomorphic to $\R^{\N}$ by \cite[Theorem~1]{BC}. Since $\N^{\N}$ is not $\sigma$-compact, neither is any nonempty open subset of $X$.
\end{proof}

\begin{example}\label{ex:trees}
Let $\Tr$ be the space of trees on $\N$, regarded as a closed subspace of $2^{\N^{<\N}}$, and put
\[
\WF=\{T\in\Tr:T\text{ has no infinite branch}\}.
\]
Then $\WF$ is separable metrizable, nonanalytic, and not
$\sigma$-compact, but both $\Cp(\WF)$ and $C_p^*(\WF)$
admit condensations onto $(\ell_2,\|\cdot\|_2)$ in ZFC.
\end{example}
\begin{proof}
A tree is a set of finite sequences closed under taking initial segments. Failure of this condition is witnessed by two coordinates, so $\Tr$ is closed in the compact Polish space $2^{\N^{<\N}}$. The set $\WF$ is $\PiC^1_1$-complete; see \cite[Section~27]{K95} or \cite[Example~1.1]{AM}. In particular it is not Borel. Since it is coanalytic, it cannot also be analytic, by the separation theorem for analytic sets.

If $\WF$ were $\sigma$-compact, each compact member of a countable compact cover would be closed in $\Tr$. Thus $\WF$ would be an $F_\sigma$ subset of $\Tr$, a contradiction. Theorem~\ref{thm:coanalytic} gives the condensation. This example lies outside the analytic existence theorem.
\end{proof}

\begin{corollary}\label{cor:exampleinverses}
For every domain $X$ in Examples~\ref{ex:baire}--\ref{ex:trees},
both $\Cp(X)$ and $C_p^*(X)$ admit condensations onto $\ell_2$,
but the inverse of every such condensation is non-Borel on
any nonempty open subset of $\ell_2$.

For each domain in Example~\ref{ex:baire}, every condensation
$\Phi:Z_X\to\ell_2$, with $Z_X=\Cp(X)$ or $C_p^*(X)$,
and every nonempty open $U\subseteq\ell_2$, the set
\[
\{x\in X:U\ni y\longmapsto(\Phi^{-1}y)(x)
\text{ is not Borel measurable}\}
\]
is open and dense in $X$.
\end{corollary}
\begin{proof}
The existence assertions and non-$\sigma$-compactness were verified above. The first conclusion follows from Theorem~\ref{thm:inverse}.  In  Example ~\ref{ex:baire} we also noted  that no nonempty open subspace is $\sigma$-compact; apply Corollary~\ref{cor:densebad}. For $X=\WF$, Proposition~\ref{prop:scalar} still makes the displayed set nonempty and open, but the density conclusion is not claimed here.
\end{proof}

By Corollary~\ref{cor:convex}, in every existence assertion of this section the Hilbert space may be replaced by an arbitrary infinite-dimensional separable Banach space with its norm topology, or by an arbitrary separable non-locally compact closed convex subset of a Fr\'echet space.

\section{Condensations over compact spaces}\label{sec:rosenthal}

This section gives a criterion for compact domains and records two permanence consequences. Nonmetrizable compact domains admitting condensations were already studied by Arhangel'skii and Pavlov \cite{AP}; their Example~7 treats the double arrow space. The descriptive ingredients used here are due to Godefroy \cite{Go} and Marciszewski--Pol \cite{MP}. We use them to distinguish Polish condensations from arbitrary metrizable images.

Recall that a \emph{Rosenthal compactum} is a compact space embeddable in the pointwise space $B_1(P)$ of real Baire-one functions on a Polish space $P$. For a countable dense $D\subseteq K$, we continue to write $C_D(K)=\{f\restr D:f\in C(K)\}\subseteq\R^D$, even when $K$ is not metrizable. We use the following classical facts about separable Rosenthal compacta. A Rosenthal compactum is Fr\'echet--Urysohn, and if it is separable then $C_D(K)$ is analytic for every countable dense $D$ \cite[Theorem~4 and the preceding discussion]{Go}. Moreover, restriction identifies the measurable spaces
\begin{equation}\label{eq:cylinder-trace}
 (C(K),\operatorname{Cyl}(C(K)))
 \quad\text{and}\quad
 (C_D(K),\mathcal B(C_D(K)))
\end{equation}
for such $K$; see \cite[proof of Theorem~9]{Go} and \cite[Section~2.1]{MP}. The equivalence between standardness of this structure and Borelness of the trace space is therefore part of the classical background.

\begin{lemma}\label{lem:rosenthal-descent}
Let $K$ be a separable Rosenthal compactum and let $D\subseteq K$ be countable dense. If $M$ is separable metrizable and $F:\Cp(K)\to M$ is continuous, then $F\circ r_D^{-1}:C_D(K)\to M$ is Borel measurable.
\end{lemma}
\begin{proof}
For each $x\in K$, choose $d_n(x)\in D$ with $d_n(x)\to x$. Consequently
\[
 \widehat e_x(a):=(r_D^{-1}a)(x)=\lim_n a(d_n(x))
\]
is Baire-one on $C_D(K)$.

We next show that each continuous $g:Y\to\R$, where $Y=\Cp(K)$, is measurable with respect to the $\sigma$-algebra generated by the evaluations. The space $Y$ is dense in $\R^K$ and has countable cellularity; see also \cite[Lemma~2 and its proof]{BKS}. For $q\in\Q$, set $U_q=\{g<q\}$. Choose a maximal pairwise disjoint family of nonempty basic open subsets of $Y$ contained in $U_q$. It is countable and its union is dense in $U_q$. This union has the form $Y\cap\pi_{A_q}^{-1}(V_q)$ for a countable $A_q\subseteq K$ and an open $V_q\subseteq\R^{A_q}$. Density of $Y$ in the full product and openness of product projections give
\[
 \overline{U_q}^{\,Y}
 =Y\cap\pi_{A_q}^{-1}\bigl(\overline{V_q}^{\,\R^{A_q}}\bigr).
\]
Thus $\overline{U_q}^{\,Y}$ is measurable with respect to countably many evaluations. For $r\in\R$, continuity of $g$ yields
\[
 \{g<r\}=\bigcup_{q\in\Q,\ q<r}\overline{U_q}^{\,Y}.
\]
It follows that $g\circ r_D^{-1}$ is Borel, since all the functions $\widehat e_x$ are Borel. Finally, apply this conclusion to the real-valued functions $y\mapsto d(F(y),m_j)$, where $(m_j)$ is a countable dense set in a compatible metric on $M$. The balls about the $m_j$ form a countable base, proving the assertion.
\end{proof}

\begin{lemma}\label{lem:borel-stabilization}
Suppose that $Z\ne\varnothing$ and $Z\cong Z\times\R^{\N}$. If $Z$ admits a condensation onto a Borel subset of a Polish space, then it condenses onto $\ell_2$.
\end{lemma}
\begin{proof}
Let $f:Z\to B\subseteq P$ be such a condensation, with $P$ Polish and $B$ Borel. The Borel space $B\times\R^{\N}$ is not $\sigma$-compact, since it contains a closed copy of $\R^{\N}$. By Pytkeev's theorem \cite{Py}, it has a condensation $q$ onto $Q$. Using the assumed absorption twice gives
\[
 Z\cong Z\times\R^{\N}\times\R^{\N}
 \xrightarrow{\ f\times\id\times\id\ }
 B\times\R^{\N}\times\R^{\N}
 \xrightarrow{\ q\times\id\ }
 Q\times\R^{\N}\cong\ell_2.
\]
The last homeomorphism is the one used in Proposition~\ref{prop:stabilize}.
\end{proof}

\begin{theorem}\label{thm:rosenthal-criterion}
Let $K$ be an infinite separable Rosenthal compactum. The following conditions are equivalent:
\begin{enumerate}
\item $C_D(K)$ is Borel in $\R^D$ for some countable dense $D\subseteq K$;
\item $(C(K),\operatorname{Cyl}(C(K)))$ is a standard Borel space;
\item $\Cp(K)$ admits a condensation onto a Polish space;
\item $\Cp(K)$ condenses onto $\ell_2$;
\item $\Cp(K)$ condenses onto $(E,w)$ for some infinite-dimensional separable Banach space $E$;
\end{enumerate}
In (i), ``some'' may equivalently be replaced by ``every''.
\end{theorem}
\begin{proof}
By \eqref{eq:cylinder-trace} and the Lusin--Souslin theorem, (i) and (ii) are equivalent, and (ii) implies (i) for every countable dense $D$. The implications (iv)$\Rightarrow$(iii) and (iv)$\Rightarrow$(v) are immediate.

We first record a descriptive observation. If an analytic subspace $T$ of a Polish space admits a Borel bijection $u$ onto a standard Borel space, then $T$ is Borel. Indeed, for every relatively open $V\subseteq T$, the sets $u(V)$ and $u(T\setminus V)$ are complementary analytic sets in the target, hence Borel by analytic separation. The inverse of $u$, regarded as a map into the Polish space containing $T$, is therefore a Borel injection. Lusin--Souslin makes its image $T$ Borel; see \cite[Sections~14--15]{K95}.

Suppose (iii) holds. Lemma~\ref{lem:rosenthal-descent} transfers the condensation to a Borel bijection on the analytic space $C_D(K)$. The observation gives (i). This argument needs only the scalar-continuous descent of that lemma; it does not assert that $r_D^{-1}$ is Borel into the full pointwise space $\Cp(K)$.

Suppose (v) holds. Choose a countable total family $(e_n^*)\subseteq E^*$ and put $J(y)=(e_n^*(y))_n$. The map $J:E_w\to\R^{\N}$ is continuous and injective. Applied to the norm-Polish space $E$, Lusin--Souslin shows that $J(E)$ is Borel. Composing the condensation with $J$ and using Lemma~\ref{lem:rosenthal-descent} gives a Borel bijection from $C_D(K)$ onto $J(E)$. The same observation proves (i).

Finally, suppose (i) holds and put $Z=\Cp(K)$. The infinite Fr\'echet--Urysohn compactum $K$ has distinct points $x_n$ converging to $x\notin\{x_n:n\in\N\}$. The finitely supported measures $(\delta_{x_n}-\delta_x)/2$ have norm one and tend pointwise to zero on $C(K)$. Thus $Z$ has the Josefson--Nissenzweig property. By Banakh--K\k{a}kol--\'Sliwa \cite[Theorem~1]{BKS},
\[
 Z\cong F\times(c_0)_p
\]
for a closed linear subspace $F$, where $(c_0)_p$ has its coordinatewise topology. If $S_0$ is a convergent sequence with its limit, then
\[
 (c_0)_p\cong\R\times(c_0)_p\cong\Cp(S_0)\cong\sigma^{\N}.
\]
The first map separates one coordinate, the second separates the value at the limit point, and the last homeomorphism is \cite[Theorem~6.2]{DM}. Since $\sigma\cong\R\times\sigma$, this proves
\[
 Z\cong Z\times\R^{\N}.
\]
This last absorption is topological; no linear absorption is claimed. Restriction is a condensation of $Z$ onto the Borel set $C_D(K)$, so Lemma~\ref{lem:borel-stabilization} proves (iv).
\end{proof}

The norm-Hilbert target in this theorem can be replaced by any infinite-dimensional separable Banach space, by the Anderson--Kadec theorem, or by the closed convex targets of Corollary~\ref{cor:convex}.

\begin{proposition}\label{prop:complemented-rosenthal}
Let $K$ be an infinite separable Rosenthal compactum and let $L$ be an infinite compact Hausdorff space. If $C(L)$ is isomorphic to a complemented subspace of $C(K)$ and $C_p(K)$ admits a condensation onto $\ell_2$, then so does $C_p(L)$. In particular, if $L$ is an infinite retract of $K$ and $C_p(K)$ condenses onto $\ell_2$, then so does $C_p(L)$.
\end{proposition}
\begin{proof}
We first show that $L$ is a separable Rosenthal compactum. Let $T:C(L)\to C(K)$ be an isomorphism onto a complemented subspace, and let $S:C(K)\to C(L)$ be bounded and satisfy $ST=\id_{C(L)}$. Then
\[
 L\longrightarrow(C(K)^*,w^*),\qquad x\longmapsto S^*(\delta_x)
\]
is a continuous injection, hence a homeomorphic embedding. By the remark following Proposition~8 of Godefroy \cite{Go}, every weak-star compact subset of $C(K)^*$ is a Rosenthal compactum. Thus $L$ is Rosenthal.

Choose a countable dense set $D\subseteq K$ and put $\mu_d=T^*(\delta_d)\in C(L)^*$ for $d\in D$. This family is total on $C(L)$: if $\mu_d(f)=0$ for every $d\in D$, then $Tf$ vanishes on the dense set $D$, hence $f=0$. By \cite[Proposition~8]{Go}, the support of the total variation measure $|\mu_d|$ is separable. Consequently, the union of their supports is separable and dense in $L$, so $L$ is separable.

We use the following measurable-space observation. If $(E,\operatorname{Cyl}(E))$ is standard Borel and $P:E\to E$ is a bounded linear projection, then $Y=P(E)$, with $\operatorname{Cyl}(Y)$, is standard Borel. Indeed, $P$ is cylindrically measurable because $e^*\circ P\in E^*$ for every $e^*\in E^*$. The diagonal of a standard Borel space is measurable, so
\[
 Y=\{z:Pz=z\}=(P,\id)^{-1}(\Delta_E)
\]
is Borel. By Hahn--Banach, $\operatorname{Cyl}(E)|_Y=\operatorname{Cyl}(Y)$. A bounded linear isomorphism is a measurable isomorphism for cylindrical structures. The criterion in Theorem~\ref{thm:rosenthal-criterion} now gives the first assertion.

If $r:K\to L\subseteq K$ is a retraction, the bounded projection $f\mapsto(f\restr L)\circ r$ has range isometric to $C(L)$, so the first assertion applies.
\end{proof}

The isomorphism invariance of the underlying descriptive structure is classical, not a new Banach-space classification assertion. For stronger estimates on the Rosenthal index under isomorphisms, see \cite[Theorem~6.3]{CCMPS}. Proposition~\ref{prop:complemented-rosenthal} interprets the measurable structure through condensations. A norm-continuous isomorphism need not be pointwise continuous, so direct composition would not prove it.

We give one example showing that a continuous image of a compactum, or a pointwise closed function subspace, need not inherit the condensation property. Write $D=2^{<\N}$, including the empty word, and for $b\in2^{\N}$ let $A_b$ be the set of its finite initial segments. For an uncountable $B\subseteq2^{\N}$, let
\[
 K_B=D\cup\{p_b:b\in B\}\cup\{\infty\}.
\]
The points of $D$ are isolated, neighborhoods of $p_b$ contain $\{p_b\}\cup(A_b\setminus F)$ for finite $F\subseteq D$, and $\infty$ is the point of the one-point compactification of the resulting locally compact space. This is the standard almost-disjoint-family construction \cite[Section~2.2 and Example~7.1]{MP}.

\begin{proposition}\label{prop:branch-quotient}
For every uncountable analytic $B\subseteq2^{\N}$, the space $K_B$ is a separable, nonmetrizable, scattered Rosenthal compactum of height three, and
\[
 \Cp(K_B)\text{ admits a condensation onto }\ell_2
 \quad\Longleftrightarrow\quad B\text{ is Borel}.
\]
If $B$ is analytic non-Borel, there is a continuous surjection $q:K_{2^{\N}}\to K_B$ with exactly one nonsingleton fiber, although $\Cp(K_B)$ admits no condensation onto any Polish space. Moreover, $C(K_B)$ is not isomorphic to any complemented subspace of $C(K_{2^{\N}})$.
\end{proposition}
\begin{proof}
Distinct branches have finite intersection. The construction yields a compact Hausdorff space with countable dense set $D$, and
\[
 K_B'=\{p_b:b\in B\}\cup\{\infty\},\qquad
 K_B''=\{\infty\},\qquad K_B'''=\varnothing.
\]
It is nonmetrizable because $\{p_b:b\in B\}$ is an uncountable discrete subspace. The map $b\mapsto A_b$ embeds $2^{\N}$ into $2^D$. Thus an analytic $B$ yields an analytic almost disjoint family, and $K_B$ is Rosenthal by \cite[Lemma~4.4]{MP}. If $B$ is Borel, the same lemma and \cite[Theorem~3.2]{MP} make $C_D(K_B)$ Borel; Theorem~\ref{thm:rosenthal-criterion} applies.

Conversely, the continuous map
\[
 \theta:2^{\N}\to\R^D,\qquad \theta(b)=\mathbf1_{A_b},
\]
satisfies
\begin{equation}\label{eq:branch-reduction}
 \theta^{-1}(C_D(K_B))=B.
\end{equation}
For $b\in B$, the indicated function extends as the characteristic function of the clopen set $A_b\cup\{p_b\}$. If $b\notin B$ and an extension $f$ existed, finite intersections of branches would force $f(p_c)=0$ for all $c\in B$. Any sequence of distinct $p_c$ converges to $\infty$, so $f(\infty)=0$. The compact set $\{|f|\ge1/2\}$ would then be contained in the discrete set $D$ and contain the infinite set $A_b$, a contradiction. This proves \eqref{eq:branch-reduction}. Non-Borelness of $B$ therefore implies non-Borelness of $C_D(K_B)$, and Theorem~\ref{thm:rosenthal-criterion} excludes every Polish condensation.

Take now an analytic non-Borel $B$ and put $K_+=K_{2^{\N}}$ and $K_-=K_B$. Define $q:K_+\to K_-$ by fixing $D$, fixing each $p_b$ with $b\in B$, and mapping all other points to $\infty$. The set
\[
 F=\{\infty\}\cup\{p_b:b\notin B\}
\]
is closed in $K_+$, since its complement is the open subspace $D\cup\{p_b:b\in B\}$. Collapsing $F$ to one point gives the one-point compactification of this complement, hence $K_+/F\cong K_-$. This proves continuity and the fiber assertion. The positive conclusion for $K_+$ and the negative conclusion for $K_-$ have already been proved. Proposition~\ref{prop:complemented-rosenthal} excludes a complemented Banach-space copy of $C(K_-)$ in $C(K_+)$.
\end{proof}

The operator $q^*:f\mapsto f\circ q$ is a norm isometry and a pointwise topological embedding. Its range consists of the functions constant on each fiber of $q$, so it is pointwise closed. Thus the last proposition also gives a closed linear subspace of $\Cp(K_+)$, itself of the form $\Cp(K_-)$, which has no Polish condensation although $\Cp(K_+)$ condenses onto $\ell_2$. This contrasts with complemented inheritance. The Borel criterion for the parameter $B$ is asserted only for this canonical branch representation, not for every almost disjoint family representing a given compactum.

\section*{Declaration on the use of ChatGPT}
ChatGPT (OpenAI) was used in the preparation of this manuscript for mathematical exploration, including the development and critical examination of proof strategies and arguments, for assistance with locating and checking references, and for drafting and revising the exposition. The authors are responsible for verifying all mathematical claims and references and take full responsibility for the final content of the manuscript.

\end{document}